\documentclass[11pt,a4paper]{article}
\usepackage[T1]{fontenc}
\usepackage{lmodern}
\usepackage[margin=29mm]{geometry}
\usepackage{microtype}
\usepackage{amsmath,amssymb,amsthm}
\usepackage{aliascnt}
\usepackage[numbers,sort&compress]{natbib}
\usepackage{xcolor}
\usepackage{hyperref}
\hypersetup{
  colorlinks=true,
  allcolors=magenta,
  pdftitle={A proof of the Kohler–Jobin inequality via eigenfunction rearrangement},
  pdfauthor={Federico Villone},
  pdfdisplaydoctitle=true
}
\providecommand{\noopsort}[1]{}
\providecommand{\doi}[1]{\href{https://doi.org/#1}{\nolinkurl{#1}}}

\AtBeginEnvironment{thebibliography}{\interlinepenalty=10000}
\numberwithin{equation}{section}
\newtheorem{theorem}{Theorem}[section]
\newaliascnt{lemma}{theorem}
\newtheorem{lemma}[lemma]{Lemma}
\aliascntresetthe{lemma}
\newaliascnt{corollary}{theorem}
\newtheorem{corollary}[corollary]{Corollary}
\aliascntresetthe{corollary}

\newcommand{\R}{\mathbb R}
\newcommand{\dd}{\,\mathrm{d}}

\title{A proof of the Kohler–Jobin inequality via eigenfunction rearrangement}
\author{Federico Villone}
\date{}

\begin{document}
\maketitle

\begin{abstract}
We investigate the relation between Chiti's comparison theorem
and the Kohler--Jobin inequality, two classical results in the
theory of rearrangements. We prove that Chiti's theorem implies
the Kohler--Jobin inequality. The proof also gives a comparison
between the corresponding deficits.
\smallskip


\end{abstract}

\section{Introduction}

Let $\Omega\subset\R^n$ be a
nonempty bounded open set, with $n\geq2$. We denote by $\lambda_1(\Omega)$ the
smallest value of $\lambda$ for which
\[
  \begin{cases}
    -\Delta u=\lambda u &\text{in }\Omega,\\[3pt]
    u=0 &\text{on }\partial\Omega
  \end{cases}
\]
admits a non-trivial weak solution in $H^1_0(\Omega)$, and by
\[
  T(\Omega):=\int_\Omega w_\Omega\dd x
\]
its torsional rigidity, where $w_\Omega\in H^1_0(\Omega)$ solves
\[
  \begin{cases}
    -\Delta w_\Omega=1 &\text{in }\Omega,\\[3pt]
    w_\Omega=0 &\text{on }\partial\Omega.
  \end{cases}
\]
If $B_0$ is a ball with $|B_0|=|\Omega|$, the Faber--Krahn
inequality \cite{Faber,Krahn,KrahnHigher} and the Saint--Venant
inequality \cite{PolyaTorsion,PolyaSzego} state that
\[
  \lambda_1(\Omega)\geq\lambda_1(B_0),\qquad
  T(\Omega)\leq T(B_0).
\]
Both results follow from Schwarz symmetrisation. However, since the
two quantities have opposite behaviours on the ball, these estimates
do not directly determine the behaviour of their product. For further
results on functionals involving these two quantities, we refer to
\cite{PolyaVanDenBerg2016,PolyaVanDenBerg2020,Functionals}.

The Kohler--Jobin inequality gives a sharp relation between the first
eigenvalue and the torsional rigidity. It states that, among bounded open sets
with prescribed torsional rigidity, the ball minimises the first
Dirichlet eigenvalue. This settles a conjecture of P\'olya and
Szeg\H{o} \cite{PolyaSzego}, originally formulated for planar
membranes. 

By the scaling properties
\begin{equation}\label{eq:scaling}
  \lambda_1(a\Omega)=a^{-2}\lambda_1(\Omega),\qquad
  T(a\Omega)=a^{n+2}T(\Omega),\qquad a>0,
\end{equation}
the inequality is equivalently expressed by the minimisation of the
scale-invariant product $\lambda_1(\Omega)T(\Omega)^{2/(n+2)}$.
We recall its statement, including the constrained formulations.

\begin{theorem}\label{thm:kj}
Let $\Omega\subset\R^n$ be a nonempty bounded open set, with $n\geq2$.
Then, for every ball $B\subset\R^n$,
\begin{equation}\label{eq:kj-product}
  \lambda_1(\Omega)T(\Omega)^{\frac{2}{n+2}}
  \geq\lambda_1(B)T(B)^{\frac{2}{n+2}}.
\end{equation}
Equality holds if and only if $\Omega$ agrees with a ball
up to a set of zero Sobolev $2$-capacity.
\end{theorem}

By \eqref{eq:scaling}, the product in \eqref{eq:kj-product} has the
same value on every ball. Consequently, the theorem is equivalent to
each of the constrained comparisons
\begin{align}
  T(B)=T(\Omega)
  &\quad\Longrightarrow\quad
  \lambda_1(\Omega)\geq\lambda_1(B),
  \label{eq:kj-fixed-torsion}\\
  \lambda_1(B)=\lambda_1(\Omega)
  &\quad\Longrightarrow\quad T(\Omega)\geq T(B).
  \label{eq:kj-fixed-eigenvalue}
\end{align}
In particular, the ball also minimises the torsional rigidity among
bounded open sets with prescribed first eigenvalue. We will use this last
formulation in the proof.

Kohler-Jobin proved the result in \cite{KJ75,KJ76}. The proofs were developed
in \cite{KJ78a,KJ78b}. Her method is based on a rearrangement
preserving the Dirichlet integral, further studied in \cite{KJ82}. We refer to \cite{Brasco} for a
modern account in arbitrary dimension and for extensions of the
method.

The Kholer--Jobin inequality also plays a role in quantitative shape
optimisation. For instance, in \cite{BrascoDPV,AllenKriventsovNeumayer}, it is used to pass from a
quantitative Saint--Venant inequality to a quantitative
Faber--Krahn inequality.


Another classical result obtained by rearrangement is Chiti's reverse
H\"older inequality for first eigenfunctions
\cite{ChitiBoll,ChitiZAMP}. Assume that $\Omega$ is connected, and let
$B$ be the ball centred at the origin such that
\[
  \lambda_1(B)=\lambda_1(\Omega)=:\lambda,
\]
and let $u$ and $z$ be positive first eigenfunctions on $\Omega$ and
$B$, respectively. Then
\begin{equation}\label{eq:reverse-holder}
  \frac{\|u\|_{L^p(\Omega)}}{\|u\|_{L^1(\Omega)}}
  \leq\frac{\|z\|_{L^p(B)}}{\|z\|_{L^1(B)}},
  \qquad 1<p\leq\infty.
\end{equation}
The first estimate of this type was proved by Payne and Rayner
\cite{PayneRayner72} for planar membranes. Higher-dimensional
results and further integral estimates were obtained in
\cite{PayneRayner73,KJ77membrane,KJ81}. Chiti's comparison theorem
provides a general form of these inequalities and also applies to
eigenfunctions of uniformly elliptic second-order operators. Among its
applications, we recall the sharp upper bound for the ratio of the
first two Dirichlet eigenvalues proved in
\cite{AshbaughBenguria}. The extension to the $p$-Laplacian was
proved by Alvino, Ferone and Trombetti \cite{AlvinoFeroneTrombetti}.

More precisely, Chiti's theorem compares the concentrations of the
two eigenfunctions. If they are normalised by
\[
  \int_\Omega u\dd x=\int_B z\dd x,
\]
then their decreasing rearrangements (defined in \autoref{sec:rearrangements}) satisfy
\begin{equation}\label{eq:intro-concentration}
  \int_0^s u^*(a)\dd a\leq\int_0^s z^*(a)\dd a,
  \qquad 0\leq s\leq|\Omega|,
\end{equation}
where $z^*$ is extended by zero beyond $|B|$. Thus the first
eigenfunction on the ball is more concentrated than the one on
$\Omega$. Applying the convex function $t\mapsto t^p$ to this
concentration comparison gives \eqref{eq:reverse-holder} for finite
$p$, while the case $p=\infty$ follows by dividing by $s$ and letting $s$ approach to zero in
\eqref{eq:intro-concentration}.

Chiti's and Kohler--Jobin's inequalities have several common features.
Both belong to the classical theory of rearrangements, and both
classical arguments start from the first eigenfunction and use its
level sets. Moreover, in the fixed-eigenvalue formulation
\eqref{eq:kj-fixed-eigenvalue}, the comparison ball is exactly the
one appearing in Chiti's theorem. 

A common comparison method can lead to both Chiti-type and
Kohler--Jobin inequalities. This is explicit in \cite{Fractional},
where the same mass concentration argument is applied to first
eigenfunctions and to generalised torsion functions. The former
application gives a reverse H\"older inequality, while the latter
gives an isoperimetric monotonicity property from which the
Kohler--Jobin inequality follows. A related argument for generalised
torsion functions is developed for the $p$-Laplacian in
\cite{EuclideanP}. These developments are connected with
Kohler-Jobin's earlier work on isoperimetric monotonicity
\cite{KJ77mono,KJ81}; see also \cite{Bandle,Hersch}.

The relation between the two inequalities is also reflected in their
quantitative versions. 
In \cite{Quantitative}, both problems are treated through a common
approach based on the stability of the Faber--Krahn inequality.
 The resulting estimates concern the
$L^q$ distance, up to translations, between normalised first
eigenfunctions in the Chiti case and the distance between Dirichlet
resolvents in the Kohler--Jobin case.

Motivated by these analogies, we seek to understand the connection
between the two inequalities. We show that Chiti's concentration
comparison itself implies the Kohler--Jobin inequality.
We use the
variational characterisation of $T(\Omega)$ with a test function of
the form $g(u)$, where $g$ is chosen so that $g(z)=w_B$. By the weak
eigenvalue equation, the resulting expression is the integral of a
function $H$ of $u$. The radial equation on the ball implies that $H$
is strictly concave, so that \eqref{eq:intro-concentration} gives
\[
  T(\Omega)\geq\int_\Omega H(u)\dd x
  \geq\int_B H(z)\dd x=T(B).
\]

The proof also gives a quantitative comparison between the two
inequalities. With $\lambda=\lambda_1(\Omega)=\lambda_1(B)$ and the
normalisations $z(0)=1$ and $\int_\Omega u\dd x=\int_B z\dd x$, we obtain
\[
  \begin{aligned}
    \lambda\bigl(T(\Omega)-T(B)\bigr)
    &\geq\|z\|_{L^2(B)}^2-\|u\|_{L^2(\Omega)}^2\\
    &\geq\int_0^{|\Omega|}|u^*(s)-z^*(s)|^2\dd s,
  \end{aligned}
\]
where $z^*$ is extended by zero beyond $|B|$; see
\autoref{cor:quantitative}. Thus the Kohler--Jobin deficit at fixed
first eigenvalue controls both the Chiti deficit for $q=1$, $p=2$,
and the squared $L^2$ distance between the decreasing rearrangements
of the first eigenfunctions. This provides a direct comparison between
the deficits considered in \cite{Quantitative}.

The paper is organised as follows. In \autoref{sec:tools}, we
fix the notation and recall the comparison results needed in the
proof. In \autoref{sec:proof}, we study the function $g$ and prove
\autoref{thm:kj}. We then derive the quantitative estimate.

\section{Notation and tools}\label{sec:tools}

Throughout the paper, $\Omega\subset\R^n$ is a nonempty bounded open set,
with $n\geq2$. We denote Lebesgue measure by $|\cdot|$, the ball of
radius $r$ centred at the origin by $B_r$, and set $\omega_n:=|B_1|$.
Functions in $H^1_0(\Omega)$ are extended by zero outside $\Omega$
whenever necessary.

\subsection{Variational characterisations and rearrangements}\label{sec:rearrangements}

The first Dirichlet
eigenvalue and the torsional rigidity admit the variational
characterisations (see, for instance, \cite[Section~1.1]{Brasco})
\begin{equation}\label{eq:rayleigh}
  \lambda_1(\Omega)=\min_{v\in H^1_0(\Omega)\setminus\{0\}}
  \frac{\displaystyle\int_\Omega |\nabla v|^2\dd x}
       {\displaystyle\int_\Omega v^2\dd x}
\end{equation}
and
\begin{equation}\label{eq:torsion-quotient}
  T(\Omega)=\max_{v\in H^1_0(\Omega)\setminus\{0\}}
  \frac{\displaystyle\left(\int_\Omega v\dd x\right)^2}
       {\displaystyle\int_\Omega |\nabla v|^2\dd x}.
\end{equation}
We will use the following equivalent formulation of
\eqref{eq:torsion-quotient}:
\begin{equation}\label{eq:torsion-max}
  T(\Omega)=\max_{v\in H^1_0(\Omega)}
  \left(2\int_\Omega v\dd x-\int_\Omega |\nabla v|^2\dd x\right).
\end{equation}
The unique maximiser in \eqref{eq:torsion-max} is the torsion function
$w_\Omega$. Indeed, its weak equation gives
\[
  \int_\Omega \nabla w_\Omega\cdot\nabla v\dd x=\int_\Omega v\dd x,
  \qquad v\in H^1_0(\Omega),
\]
and, in particular,
\[
  T(\Omega)=\int_\Omega w_\Omega\dd x=\int_\Omega |\nabla w_\Omega|^2\dd x.
\]

We now recall the definitions and properties of
decreasing rearrangements used below; see \cite[Section~1.1]{Kesavan}.
Let $v:\Omega\to[0,+\infty)$ be measurable. Its distribution function
and decreasing rearrangement are defined by
\[
  \mu_v(t):=|\{x\in \Omega:v(x)>t\}|,\qquad t\geq0,
\]
and
\[
  v^*(s):=\inf\{t\geq0:\mu_v(t)\leq s\},
  \qquad 0<s<|\Omega|,
\]
respectively. We set $v^*(0)=\|v\|_{L^\infty(\Omega)}$ and extend $v^*$
by zero for $s\geq|\Omega|$. The functions $v$ and $v^*$ are
equimeasurable; see \cite[Proposition~1.1.3]{Kesavan}.
In particular, for bounded $v$ and continuous $F$ on
$[0,\|v\|_{L^\infty(\Omega)}]$,
\begin{equation}\label{eq:equimeasurable}
  \int_\Omega F(v)\dd x=\int_0^{|\Omega|}F(v^*(s))\dd s.
\end{equation}
This integral identity is a consequence of
\cite[Theorem~1.1.1 and Corollary~1.1.3]{Kesavan}.
Let $z$ be a positive first Dirichlet eigenfunction on $B_R$.
By rotational invariance and simplicity of the first eigenvalue, there
exists a radial profile $\varphi:[0,R]\to[0,+\infty)$ such that
\begin{equation}\label{eq:radial-profile}
  z(x)=\varphi(|x|),\qquad x\in B_R.
\end{equation}
The radial eigenvalue equation gives $\varphi'(r)<0$ for $0<r\leq R$.
Consequently,
\begin{equation}\label{eq:profile-rearrangement}
  \varphi(r)=z^*(\omega_nr^n),\qquad
  z^*(s)=\varphi\!\left(\left(\frac{s}{\omega_n}\right)^{1/n}\right).
\end{equation}
The first identity holds for $0<r<R$ and the second for
$0<s<|B_R|$. Thus, $\varphi$ uses the radius variable $r$, while
$z^*$ uses the measure variable $s=\omega_nr^n$. This gives
\begin{equation}\label{eq:profile-derivative}
  (z^*)'(s)=\frac{\varphi'(r)}{n\omega_nr^{n-1}},
  \qquad s=\omega_nr^n,
\end{equation}
and
\[
  \int_{B_R}z\dd x
  =n\omega_n\int_0^R\varphi(r)r^{n-1}\dd r
  =\int_0^{|B_R|}z^*(s)\dd s.
\]

\subsection{Integral comparisons and Chiti's theorem}

We recall the following integral comparison due to
Hardy--Littlewood--P\'olya \cite{HardyLittlewoodPolya}; see
\cite[Proposition~14.H.1.a, p.~607]{Majorization}. We include a short
proof of the formulation used below.

\begin{lemma}\label{lem:convex-comparison}
Let $L,M>0$ and let $f,h:(0,L)\to[0,M]$ be nonincreasing functions
such that
\[
  \int_0^s f(a)\dd a\leq\int_0^s h(a)\dd a
  \quad(0\leq s\leq L),\qquad
  \int_0^L f(a)\dd a=\int_0^L h(a)\dd a.
\]
Then, for every convex $F\in C^1([0,M])$,
\[
  \int_0^L F(f(s))\dd s\leq\int_0^L F(h(s))\dd s.
\]
For concave $F\in C^1([0,M])$, the inequality is reversed.
If $F$ is strictly convex or strictly concave, equality holds if and
only if $f=h$ almost everywhere in $(0,L)$.
\end{lemma}

\begin{proof}
Assume first that $F$ is convex, and let
$D(s):=\int_0^s(h-f)\dd a$. By assumption, $D\geq0$ and
$D(0)=D(L)=0$. By convexity,
\[
  F(f)-F(h)\leq F'(f)(f-h)=-F'(f)D'.
\]
Since $F'$ is nondecreasing and $f$ is nonincreasing, $F'(f)$ is
nonincreasing. Integrating by parts, we obtain
\[
  \int_0^L[F(f)-F(h)]\dd s
  \leq-\int_0^L F'(f)D'\dd s
  =\int_{(0,L)}D\dd[F'(f)]\leq0,
\]
where the last integral is understood in the Stieltjes sense.
If $F$ is strictly convex, the first inequality is strict wherever
$f\neq h$. Hence equality implies $f=h$ almost everywhere, and the
converse is immediate. The assertions for concave functions follow
by applying the convex case to $-F$.
\end{proof}

We recall the mass concentration form of Chiti's theorem
\cite{ChitiBoll,ChitiZAMP}; see \cite[Theorem~2.5]{Quantitative}
for the formulation below and \cite[Section~4.3]{Kesavan} for the
classical comparison argument. We also refer to \cite{AlvinoFeroneTrombetti} for the
comparison proof in the more general setting of the $p$-Laplacian.

\begin{theorem}\label{thm:chiti}
Let $\Omega\subset\R^n$ be a nonempty bounded open connected set,
with $n\geq2$, and let
$B$ be the ball centred at the origin such that
$\lambda_1(B)=\lambda_1(\Omega)$. Let $u$ and $z$ be positive first
Dirichlet eigenfunctions on $\Omega$ and $B$, respectively,
normalised by
\[
  \int_\Omega u\dd x=\int_B z\dd x.
\]
Then $|B|\leq|\Omega|$ and
\begin{equation}\label{eq:chiti}
  \int_0^s u^*(a)\dd a\leq\int_0^s z^*(a)\dd a,
  \qquad 0\leq s\leq|\Omega|,
\end{equation}
where $z^*$ is extended by zero beyond $|B|$. Equality holds at
$s=0$ and $s=|\Omega|$. Moreover,
\[
  \|u\|_{L^p(\Omega)}\leq\|z\|_{L^p(B)},
  \qquad 1<p\leq\infty.
\]
For every convex
$F\in C^1([0,\|z\|_{L^\infty(B)}])$ with $F(0)=0$,
\begin{equation}\label{eq:chiti-integral}
  \int_\Omega F(u)\dd x\leq\int_B F(z)\dd x.
\end{equation}
For concave $F$, the inequality is reversed. If $F$ is strictly convex
or strictly concave, equality holds if and only if $u^*=z^*$ almost
everywhere in $(0,|\Omega|)$.
\end{theorem}

\begin{proof}[Sketch of the proof]
The volume comparison follows from Faber--Krahn. Set
$\lambda:=\lambda_1(\Omega)=\lambda_1(B)$ and
\[
  D(s):=\int_0^s\bigl(z^*(a)-u^*(a)\bigr)\dd a,
  \qquad 0\leq s\leq|\Omega|.
\]
By the normalisation, $D(0)=D(|\Omega|)=0$.

We want to prove that $D\geq0$. Talenti's differential estimate
\cite{Talenti} gives
\begin{equation}\label{eq:talenti}
  -n^2\omega_n^{2/n}s^{2-2/n}(u^*)'(s)
  \leq\lambda\int_0^s u^*(a)\dd a,
\end{equation}
with equality for $z^*$, for almost every $s\in(0,|B|)$.

We first prove that
\[
  u^*(0)\leq z^*(0),
\]
which is the $L^\infty$ comparison. Suppose by contradiction that
$u^*(0)>z^*(0)$, and let
\[
  S:=\sup\bigl\{s\in(0,|B|]:
    u^*>z^*\text{ in }[0,s)\bigr\}.
\]
If $S=|B|$, then $u^*>z^*$ in $(0,|B|)$, while $u^*\geq z^*=0$
beyond $|B|$. This contradicts the equality of the total integrals.

If $S<|B|$, continuity gives $u^*(S)=z^*(S)$. Define
\[
  w(s):=
  \begin{cases}
    u^*(s),&0\leq s<S,\\
    z^*(s),&S\leq s\leq|B|.
  \end{cases}
\]
By \eqref{eq:talenti},
\[
  -n^2\omega_n^{2/n}s^{2-2/n}w'(s)
  \leq\lambda\int_0^s w(a)\dd a.
\]
The inequality is strict for almost every $s\in(S,|B|)$, because
$w=z^*$ there and
\[
  \int_0^s w(a)\dd a-\int_0^s z^*(a)\dd a
  =\int_0^S\bigl(u^*(a)-z^*(a)\bigr)\dd a>0.
\]
The radial function $v(x):=w(\omega_n|x|^n)$ belongs to $H^1_0(B)$.
Multiplying the differential inequality by $-w'$ and integrating,
we obtain
\[
  \begin{aligned}
    \int_B|\nabla v|^2\dd x
    &=n^2\omega_n^{2/n}
      \int_0^{|B|}s^{2-2/n}|w'(s)|^2\dd s\\
    &<\lambda\int_0^{|B|}(-w'(s))
      \left(\int_0^s w(a)\dd a\right)\dd s\\
    &=\lambda\int_0^{|B|}w(s)^2\dd s
    =\lambda\int_Bv^2\dd x.
  \end{aligned}
\]
This contradicts \eqref{eq:rayleigh} and proves the
$L^\infty$ comparison.

We next show that $u^*$ cannot cross $z^*$ from above.
Suppose that
\[
  u^*(a)>z^*(a),\qquad u^*(b)\leq z^*(b)
\]
for some $0<a<b<|B|$, and define
\[
  w(s):=
  \begin{cases}
    \max\{u^*(s),z^*(s)\},&0\leq s<b,\\
    z^*(s),&b\leq s\leq|B|.
  \end{cases}
\]
Since $w\geq u^*$ on $(0,b)$ and $w\geq z^*$ on $(0,|B|)$,
\eqref{eq:talenti} gives
\[
  -n^2\omega_n^{2/n}s^{2-2/n}w'(s)
  \leq\lambda\int_0^s w(t)\dd t.
\]
Moreover, continuity and $u^*(a)>z^*(a)$ imply
\[
  \int_0^b\bigl(w(s)-z^*(s)\bigr)\dd s>0.
\]
The differential inequality is therefore strict for almost every
$s\in(b,|B|)$. As before,
$v(x):=w(\omega_n|x|^n)$ belongs to $H^1_0(B)$ and satisfies
\[
  \frac{\displaystyle\int_B|\nabla v|^2\dd x}
       {\displaystyle\int_Bv^2\dd x}<\lambda,
\]
again contradicting \eqref{eq:rayleigh}.

Consequently, there exists $s_0\in[0,|B|]$ such that
$u^*\leq z^*$ before $s_0$ and $u^*\geq z^*$ after $s_0$,
with the usual zero extension of $z^*$. Hence $D$ is
nondecreasing before $s_0$ and nonincreasing after $s_0$.
Since $D(0)=D(|\Omega|)=0$, we conclude that $D\geq0$.
This proves \eqref{eq:chiti}.

Finally, applying \autoref{lem:convex-comparison} to $u^*$ and $z^*$
and using equimeasurability gives \eqref{eq:chiti-integral} and
the $L^p$ comparison.
Applying the same argument to $-F$ gives the concave comparison.
The equality cases for strictly convex or strictly concave $F$
follow from the equality statement in
\autoref{lem:convex-comparison}.
\end{proof}

Chiti's theorem also admits a version in which the eigenfunctions
are normalised to have equal $L^q$ norms, for any finite $q\geq1$,
and the concentration comparison concerns their $q$-th powers.
Throughout this paper, we use only the case $q=1$.

\section{Proof of the Kohler--Jobin inequality}\label{sec:proof}

It is enough to prove \autoref{thm:kj} for connected open sets.
Indeed, if $\Omega$ is disconnected, consider $(\Omega_j)_j$ its connected components.
Since the first eigenvalue is attained, there is a component
$\Omega_{j_0}$ such that
\[
  \lambda_1(\Omega_{j_0})=\lambda_1(\Omega),\qquad
  T(\Omega)=\sum_j T(\Omega_j)> T(\Omega_{j_0}).
\]
Thus
\[\lambda(\Omega)T(\Omega)^{\frac{2}{n+2}}>\lambda(\Omega_{j_0})T(\Omega_{j_0})^{\frac{2}{n+2}},\]
and $\Omega$ is not a minimum. 

Therefore, we henceforth assume that $\Omega$ is connected.

Let $B=B_R$ be the ball such that
\[
  \lambda_1(B)=\lambda_1(\Omega)=:\lambda,
\]
and let $u$ and $z$ be the positive first eigenfunctions on $\Omega$
and $B$, normalised by
\[
  z(0)=1,\qquad\int_\Omega u\dd x=\int_B z\dd x.
\]
As in \autoref{sec:tools}, we denote by $\varphi$ the radial
profile of $z$, so that $z(x)=\varphi(|x|)$.

We first study the function expressing $w_B$ in terms of $z$.
Since $\varphi$ is strictly decreasing from $1$ to $0$, there exists
a unique function $g:[0,1]\to\R$ such that
\begin{equation}\label{eq:definition-g}
  g(\varphi(r))=\frac{R^2-r^2}{2n},\qquad 0\leq r\leq R.
\end{equation}
Equivalently,
\[
  g(t)=\frac{R^2-[\varphi^{-1}(t)]^2}{2n},
  \qquad t\in[0,1],
\]
and $g(z(x))=w_B(x)$ for every $x\in B$.
The following lemma gives the properties of $g$ needed in the proof.

\begin{lemma}\label{lem:g}
Let $z$ be the positive first Dirichlet eigenfunction on
$B_R\subset\R^n$, with $n\geq2$, normalised by $z(0)=1$, and let
$\lambda:=\lambda_1(B_R)$. Let $\varphi$ be its radial profile and
let $g$ be defined by \eqref{eq:definition-g}. Then
$g\in C^1([0,1])\cap C^\infty((0,1))$, $g(0)=0$, and, for every $t\in(0,1)$,
\begin{equation}\label{eq:g-properties}
  g'(t)>0,\qquad g''(t)\leq0,\qquad
  1-\lambda t g'(t)\geq0.
\end{equation}
\end{lemma}

\begin{proof}
The radial profile $\varphi$ satisfies
\[
  \begin{cases}
    -(r^{n-1}\varphi'(r))'=\lambda r^{n-1}\varphi(r),&0<r<R,\\[3pt]
    \varphi'(0)=0,\qquad\varphi(R)=0.
  \end{cases}
\]
Integrating from $0$ to $r$, we obtain
\begin{equation}\label{eq:z-prime}
  -r^{n-1}\varphi'(r)
  =\lambda\int_0^r\varphi(\rho)\rho^{n-1}\dd\rho>0,
  \qquad 0<r\leq R.
\end{equation}
In particular, $\varphi'(r)<0$ for $0<r\leq R$.
Differentiating \eqref{eq:definition-g}, we get
\begin{equation}\label{eq:derivative-g}
  g'(\varphi(r))=-\frac{r}{n\varphi'(r)}
  =\frac{r^n}{n\lambda\displaystyle\int_0^r
    \varphi(\rho)\rho^{n-1}\dd\rho}>0,
  \qquad 0<r<R.
\end{equation}

The inverse $\varphi^{-1}$ is continuous on $[0,1]$, so $g$ is
continuous on $[0,1]$ and $g(0)=0$. Since $\varphi'(r)<0$ for
$0<r\leq R$, the inverse function theorem gives
$g\in C^\infty([0,1))$ and
\begin{equation}\label{eq:g-prime-zero}
  g'(0)=-\frac{R}{n\varphi'(R)}.
\end{equation}
Moreover, by \eqref{eq:derivative-g} and $\varphi(0)=1$,
\begin{equation}\label{eq:g-prime-one}
  \lim_{t\to1^-}g'(t)
  =\lim_{r\to0^+}\frac{r^n}{n\lambda\displaystyle\int_0^r
    \varphi(\rho)\rho^{n-1}\dd\rho}
  =\frac1\lambda.
\end{equation}
Thus, $g'(1)=1/\lambda$, and 
$g\in C^1([0,1])$.

Since $\varphi$ is decreasing,
\begin{equation}\label{eq:radial-average}
  n\int_0^r\varphi(\rho)\rho^{n-1}\dd\rho
  \geq r^n\varphi(r),\qquad 0<r\leq R.
\end{equation}
Together with \eqref{eq:derivative-g}, this gives
\[
  \lambda\varphi(r)g'(\varphi(r))
  =\frac{r^n\varphi(r)}{n\displaystyle\int_0^r
    \varphi(\rho)\rho^{n-1}\dd\rho}\leq1.
\]
Finally, differentiating the first expression in
\eqref{eq:derivative-g} and using the radial equation, we obtain
\[
  g''(\varphi(r))
  =\frac{r\varphi''(r)-\varphi'(r)}{n\varphi'(r)^3}
  =\frac{-n\varphi'(r)-\lambda r\varphi(r)}{n\varphi'(r)^3}.
\]
By \eqref{eq:z-prime} and \eqref{eq:radial-average}, the numerator
is nonnegative. Since $\varphi'<0$, we have $g''\leq0$.
\end{proof}

\begin{proof}[Proof of \autoref{thm:kj}]
We first prove the fixed-eigenvalue formulation \eqref{eq:kj-fixed-eigenvalue}.
By \autoref{thm:chiti}, we have $0\leq u\leq1$.
Moreover, \autoref{lem:g} implies that $g$ is Lipschitz on
$[0,1]$ and $g(0)=0$. The Sobolev chain rule therefore gives $g(u)\in H^1_0(\Omega)$.
Using $g(u)$ as a test function in \eqref{eq:torsion-max}, we obtain
\begin{equation}\label{eq:torsion-test}
  T(\Omega)\geq2\int_\Omega g(u)\dd x
  -\int_\Omega|\nabla g(u)|^2\dd x.
\end{equation}

Let
\[
  G(t):=\int_0^t g'(a)^2\dd a,\qquad t\in[0,1].
\]
Since $G$ is Lipschitz and $G(0)=0$, we have
$G(u)\in H^1_0(\Omega)$. Hence, using $G(u)$ as a test function
in the weak equation for $u$, we get
\begin{equation}\label{eq:test}
  \begin{aligned}
    \int_\Omega|\nabla g(u)|^2\dd x
    &=\int_\Omega g'(u)^2|\nabla u|^2\dd x\\
    &=\int_\Omega\nabla u\cdot\nabla G(u)\dd x
    =\lambda\int_\Omega uG(u)\dd x.
  \end{aligned}
\end{equation}
Define
\begin{equation}\label{eq:def-H}
  H(t):=2g(t)-\lambda tG(t),\qquad t\in[0,1].
\end{equation}
By \eqref{eq:torsion-test} and \eqref{eq:test},
\begin{equation}\label{eq:H-lower-bound}
  T(\Omega)\geq\int_\Omega H(u)\dd x.
\end{equation}
On the ball, $g(z)=w_B$. Therefore, equality holds in the variational
principle, and the same computation with $G(z)$ gives
\[
  T(B)=2\int_B g(z)\dd x-\int_B|\nabla g(z)|^2\dd x
  =\int_B H(z)\dd x.
\]
Consequently,
\begin{equation}\label{eq:difference}
  T(\Omega)-T(B)
  \geq\int_\Omega H(u)\dd x-\int_B H(z)\dd x.
\end{equation}

We now prove that $H$ is strictly concave. Since $G'=g'^2$,
for every $t\in(0,1)$ we have
\begin{align}
  H'(t)&=2g'(t)-\lambda G(t)-\lambda t g'(t)^2,\notag\\
  H''(t)&=2g''(t)-2\lambda g'(t)^2
    -2\lambda t g'(t)g''(t)\notag\\
  &=2g''(t)\bigl(1-\lambda t g'(t)\bigr)
    -2\lambda g'(t)^2.\label{eq:H-second}
\end{align}
By \autoref{lem:g}, the first term in the last line is nonpositive,
while the second one is strictly negative. Hence $H''<0$ in $(0,1)$.
Since $H\in C^1([0,1])$, it follows that $H$ is strictly concave on
$[0,1]$.

Since $H(0)=0$, the concave formulation of
\autoref{thm:chiti} gives
\begin{equation}\label{eq:H-comp}
  \int_\Omega H(u)\dd x\geq\int_B H(z)\dd x.
\end{equation}
Combining \eqref{eq:difference} and \eqref{eq:H-comp}, we obtain
$T(\Omega)\geq T(B)$.

Assume now that $T(\Omega)=T(B)$. Then
\[
  T(B)=T(\Omega)\geq\int_\Omega H(u)\dd x
  \geq\int_B H(z)\dd x=T(B),
\]
so equality holds in \eqref{eq:H-comp}. The strict concavity of
$H$, together with \autoref{thm:chiti}, gives
\[
  u^*(s)=z^*(s)\qquad\text{for almost every }s\in(0,|\Omega|).
\]
Since $u>0$ in $\Omega$, we have $u^*(s)>0$ for $0<s<|\Omega|$.
On the other hand, $z^*=0$ for $s\geq|B|$. Thus $|\Omega|=|B|$.
By construction, $\lambda_1(\Omega)=\lambda_1(B)$, so that equality
holds in the Faber--Krahn inequality. Therefore, $\Omega$ agrees with
a translate of $B$ up to a set of zero Sobolev $2$-capacity; see
\cite[Section~3.2, p.~33]{LamboleyPierre}.

The product formulation and the fixed-torsion formulation follow
from \eqref{eq:scaling}, as observed in the introduction.
\end{proof}

\begin{corollary}\label{cor:quantitative}
Let $\Omega$, $B$, $\lambda$, $u$ and $z$ be as in the proof of
\autoref{thm:kj}, with $z(0)=1$ and
$\int_\Omega u\dd x=\int_B z\dd x$. Then
\begin{equation}\label{eq:quantitative}
  \begin{aligned}
    \lambda\bigl(T(\Omega)-T(B)\bigr)
    &\geq \|z\|_{L^2(B)}^2-\|u\|_{L^2(\Omega)}^2\\
    &\geq \int_0^{|\Omega|}|u^*(s)-z^*(s)|^2\dd s,
  \end{aligned}
\end{equation}
where $z^*$ is extended by zero beyond $|B|$.
\end{corollary}

\begin{proof}
By \eqref{eq:g-prime-one}, we have $g'(1)=1/\lambda$.
Since $g''\leq0$ by \autoref{lem:g}, we have $g'(t)\geq1/\lambda$
for every $t\in[0,1]$.
It follows from \eqref{eq:H-second} that
\[
  H''(t)\leq-\frac{2}{\lambda},\qquad t\in(0,1).
\]
Thus the function $t\mapsto H(t)+t^2/\lambda$ is concave on $[0,1]$
and vanishes at zero. Applying the concave formulation of \autoref{thm:chiti} to this
function and using \eqref{eq:difference}, we obtain
\[
  T(\Omega)-T(B)
  \geq\frac{\|z\|_{L^2(B)}^2-\|u\|_{L^2(\Omega)}^2}{\lambda},
\]
which proves the first inequality in \eqref{eq:quantitative}.

For the second one, set $D(s):=\int_0^s(z^*(a)-u^*(a))\dd a$.
By \eqref{eq:chiti}, $D\geq0$ and
$D(0)=D(|\Omega|)=0$. Since $u^*$ is nonincreasing, integration
by parts gives
\[
  \int_0^{|\Omega|}u^*(z^*-u^*)\dd s
  =-\int_{(0,|\Omega|)}D\dd u^*\geq0.
\]
Consequently, by equimeasurability,
\[
  \begin{aligned}
    \|z\|_{L^2(B)}^2-\|u\|_{L^2(\Omega)}^2
    &=\int_0^{|\Omega|}|z^*-u^*|^2\dd s
    +2\int_0^{|\Omega|}u^*(z^*-u^*)\dd s\\
    &\geq\int_0^{|\Omega|}|z^*-u^*|^2\dd s.
  \end{aligned}
\]
This concludes the proof.
\end{proof}

\section*{Acknowledgements}
The author is a member of, and was partially supported by, Gruppo
Nazionale per l'Analisi Matematica, la Probabilit\`a e le loro
Applicazioni (GNAMPA) of Istituto Nazionale di Alta Matematica (INdAM).

\section*{Declaration of generative AI use}
The author used ChatGPT (OpenAI, GPT-6.2) solely to improve 
the English language and readability of this article. 
No generative AI tools were used to develop mathematical 
arguments or scientific results. The authors take full 
responsibility for the content of this article.

\bibliographystyle{abbrvnat}
\bibliography{references}
\bigskip

{\small
\noindent
\textit{E-mail address:}
\href{mailto:f.villone@ssmeridionale.it}
{\texttt{f.villone@ssmeridionale.it}}

\smallskip

\noindent
\textsc{Mathematical and Physical Sciences for Advanced Materials
and Technologies, Scuola Superiore Meridionale,
Via Mezzocannone 4, 80134 Napoli, Italy.}
\par
}

\end{document}